\documentclass[11pt,letterpaper]{article}
\usepackage[T1]{fontenc}
\ifdefined\XeTeXversion\else\usepackage[utf8]{inputenc}\fi
\usepackage{lmodern}
\usepackage{xcolor}
\definecolor{refblue}{HTML}{0000FF}
\usepackage{microtype}
\usepackage{amsmath,amssymb,amsthm,mathtools}
\usepackage[margin=24mm,top=19mm,bottom=20mm,footskip=10mm]{geometry}
\makeatletter
\IfFileExists{indentfirst.sty}{\usepackage{indentfirst}}{%
  \let\@afterindentfalse\@afterindenttrue
  \@afterindenttrue
}
\makeatother
\IfFileExists{psdextra.def}{\usepackage[hidelinks,pdfencoding=auto,psdextra]{hyperref}}%
  {\usepackage[hidelinks,unicode]{hyperref}}
\IfFileExists{bookmark.sty}{\usepackage{bookmark}}{}
\IfFileExists{setspace.sty}{\usepackage{setspace}}{%
  \everydisplay\expandafter{\the\everydisplay
    \abovedisplayskip\baselinestretch\abovedisplayskip
    \belowdisplayskip\baselinestretch\belowdisplayskip
    \abovedisplayshortskip\baselinestretch\abovedisplayshortskip
    \belowdisplayshortskip\baselinestretch\belowdisplayshortskip}
}
\usepackage{enumitem}
\providecommand{\setstretch}[1]{\renewcommand{\baselinestretch}{#1}\normalsize}
\makeatletter
\@ifpackageloaded{setspace}{}{%
  \AddToHook{cmd/footnotesize/before}{\renewcommand{\baselinestretch}{1}}}
\makeatother
\ifdefined\XeTeXversion
  \AddToHook{cmd/footnotesize/before}{\fontencoding{TU}}
  \DeclareMathSizes{9}{10}{6}{5}
\fi

\allowdisplaybreaks[1]
\newtheorem{theorem}{Theorem}[section]
\newtheorem{lemma}[theorem]{Lemma}
\newtheorem{corollary}[theorem]{Corollary}
\newtheorem{problem}[theorem]{Problem}
\newtheorem{conjecture}[theorem]{Conjecture}
\newtheorem{claim}{Claim}
\theoremstyle{definition}
\newtheorem{definition}[theorem]{Definition}
\theoremstyle{remark}

\newcommand{\er}{\mathcal R}
\newcommand{\ud}{\mathbin{\dot\cup}}
\newcommand{\tail}{\operatorname{tail}}
\newcommand{\head}{\operatorname{head}}
\newcommand{\abs}[1]{\lvert #1\rvert}
\newcommand{\unit}[1]{e_{#1}}
\newcommand{\degm}[2]{d^{-}_{#1}(#2)}
\newcommand{\ind}{\alpha_2}
\newcommand{\CE}{Chv\'atal--Erd\H{o}s}

\makeatletter
\renewcommand{\@fnsymbol}[1]{\@arabic{#1}}
\makeatother

\hypersetup
{
	pdftitle={A sharp arc-connectivity condition for spanning closed trails},
	pdfauthor={Na Chen, Jifu Lin},
	colorlinks=true,
	linkcolor=black,
	filecolor=black,
	urlcolor=black,
	citecolor=black,
}
\title{\vspace{-1.2em}\Large\bfseries
	A sharp arc-connectivity condition for spanning closed trails}

\author{
	Na Chen\thanks{School of Mathematical Sciences, East China Normal University, Shanghai, China. E-mail: na\_chen@126.com.}\quad\quad
	Jifu Lin\thanks{Corresponding author. School of Mathematical Sciences, East China Normal University, Shanghai, China. E-mail: jifulin01@163.com.}
}
\date{}

\begin{document}
	\maketitle
	\vspace{-2.5em}

\begin{abstract}
A digraph $D$ is supereulerian if it contains a spanning closed trail.
Let $\lambda(D)$ and $\alpha(D)$ denote the arc-connectivity and
independence number of $D$, respectively, and let $\alpha_2(D)$
denote the maximum order of an induced subdigraph of $D$ containing
no directed $2$-cycle.
We prove that every digraph $D$ of order at least two satisfying
$\lambda(D)\ge\min\{\alpha(D),\alpha_2(D)-1\}$ is supereulerian.
This bound is sharp.
In particular, our result confirms the conjecture of
Bang-Jensen and Thomass\'e that $\lambda(D)\ge\alpha(D)$
suffices for supereulerianity.
As applications, we settle two conjectures of Bang-Jensen, Havet, and Yeo
on spanning closed trails after the deletion of prescribed arcs from
semicomplete digraphs and answer two questions of Liu and Zhou on sharp
arc-connectivity conditions for supereulerianity in terms of $\alpha(D)$
and $\alpha_2(D)$.
\end{abstract}

\textbf{Keywords:} supereulerian digraph;\,spanning closed trail;\,arc-connectivity;\,independence number

\textbf{MSC 2020:} 05C45; 05C20; 05C40.

\hypersetup{linkcolor=refblue,citecolor=refblue}
\section{Introduction}\label{sec:intro}

All digraphs are finite and loopless. Opposite and parallel arcs are allowed,
and parallel copies are counted separately. All walks, trails, paths and cycles
are directed. A digraph is \emph{supereulerian} if it has a closed trail visiting
every vertex. Such a trail may repeat vertices but uses each arc at most once.
Let $V(D)$ and $A(D)$ denote the vertex set and the arc set of a digraph $D$, respectively.
Two distinct vertices are adjacent if an arc joins them in either direction.
The independence number $\alpha(D)$ is the maximum cardinality of a set of
pairwise nonadjacent vertices. For $X\subseteq V(D)$, let $D[X]$ be the
subdigraph induced by $X$ and let $\degm{D}{X}$ be the number of arcs from
$V(D)\setminus X$ to $X$. The \emph{arc-connectivity} of a digraph $D$ of order at
least two is
\[
 \lambda(D)=\min_{\varnothing\ne X\subsetneq V(D)}\degm{D}{X}.
\]

In 1972, Chv\'atal and Erd\H{o}s~\cite{CE} proved that a graph $G$ of order
at least three is Hamiltonian if its vertex-connectivity $\kappa(G)$ is at
least its independence number $\alpha(G)$. For a digraph $D$ of order at
least two, let $\kappa(D)$ be the minimum number of vertices whose deletion
leaves a digraph that is not strongly connected or has only one vertex.
The analogous statement fails for digraphs, since there are non-Hamiltonian
digraphs $D$ with $\kappa(D)=\alpha(D)=2$~\cite{KO,T}. In 2011, Bang-Jensen and Thomass\'e proposed
the following conjecture on spanning closed trails (unpublished; see~\cite{BM}).

\begin{conjecture}[{Bang-Jensen and Thomass\'e, see~\cite{BM}}]\label{conj:BJT}
Every digraph $D$ of order at least two with $\lambda(D)\ge\alpha(D)$ is
supereulerian.
\end{conjecture}

We recall results on Conjecture~\ref{conj:BJT} for digraphs without parallel arcs.
Bessy and Thomass\'e~\cite{BT} proved Gallai's conjecture that in any strongly
connected digraph $D$ of order at least two, at most $\alpha(D)$ cycles
suffice to cover $V(D)$. These cycles may share arcs. A digraph is
\emph{balanced} if every vertex has equal indegree and outdegree. Since
balanced digraphs decompose into cycles, a digraph is supereulerian if and
only if it has arc-disjoint cycles whose union is connected and spanning.

Bang-Jensen and Maddaloni~\cite{BM} proved that $\lambda(D)\ge\alpha(D)$
guarantees an \emph{Eulerian factor}, that is, a spanning subdigraph in which
every vertex has equal positive indegree and outdegree
(see also~\cite{A}). Such a factor may have several components.
They showed that a strongly connected semicomplete multipartite digraph with
an Eulerian factor is supereulerian. They also proved Conjecture~\ref{conj:BJT}
for quasi-transitive digraphs and established its undirected analogue with
edge-connectivity in place of arc-connectivity for graphs of order at least three.
Liu, Tian, and Li~\cite{LTL} verified Conjecture~\ref{conj:BJT} for
strongly connected locally semicomplete multipartite digraphs.
Dong, Liu, and Meng~\cite{DLM} verified it for
$3$-path-quasi-transitive digraphs.

The matching number $\nu(D)$ is the maximum size of a matching in the
underlying graph of $D$. Several authors have used it in place of $\alpha(D)$. Algefari and Lai~\cite{AL} proved that every
strongly connected digraph $D$ with $\lambda(D)\ge\nu(D)$ is supereulerian.
Liu, Lasfar, Wei, Zhang, and Lai~\cite{LLWZL} showed that the weaker
condition $\lambda(D)\ge\nu(D)-1$ suffices when $\nu(D)\ge3$ and
$|V(D)|\ge\max\{12,2\nu(D)+3\}$.
The bound $\lambda(D)\ge\lfloor\nu(D)/2\rfloor+1$ was established for
bipartite digraphs by Zhang, Liu, Wang, and Lai~\cite{ZLWL} and for oriented
graphs by Wei and Lai~\cite{WL}. For bipartite digraphs it follows that $\lambda(D)\ge\lfloor\alpha(D)/2\rfloor+1$ suffices,
since either part is independent and meets every edge.

Following Thomassen~\cite{T}, we also consider the parameter
\[
 \ind(D)=\max\{\abs X:X\subseteq V(D),\ D[X]\text{ contains no directed }2\text{-cycle}\}.
\]
Clearly, $\alpha(D)\le\ind(D)$, with $\ind(D)=\abs{V(D)}$ if $D$ is oriented.
Jackson~\cite{J} bounded the vertex-connectivity sufficient for a Hamilton
cycle by a function of $\ind(D)$. Ai and Shi~\cite{AS} obtained a quadratic
bound, Li and Ning~\cite{LN} a near-linear bound, and
Ai, Hao, and Shi~\cite{AHS} a linear bound.

For strong digraphs with $\ind(D)=2$, Zhang, Yang, Lai, and Liu~\cite{ZYLL}
characterized those admitting a spanning $(x,y)$-trail for every ordered
pair of vertices $x,y$. For related characterizations of supereulerianity
when $\ind(D)=3$ or $4$, see Liu, Zhao, Yang, and Lai~\cite{LZYL} and
Liu and Zhou~\cite{LZ}, respectively. We discuss these results in
Section~\ref{subsec:LZ}.

In this paper, we confirm Conjecture~\ref{conj:BJT}. Our main result is as follows.

\begin{theorem}\label{thm:main}
Let $D$ be a digraph of order at least two. If $\lambda(D)\ge\min\{\alpha(D),\ind(D)-1\}$,
then $D$ contains a spanning closed directed trail. This bound is sharp.
\end{theorem}

The rest of the paper is organized as follows. Section~\ref{sec:prelim}
introduces the notation and proves a lemma on arcs leaving a vertex set.
In Section~\ref{mainresult} we first show how to remove one unit of excess
outdegree without splitting any component. We then apply this result to close
a spanning open trail and show that the bound in Theorem~\ref{thm:main}
is sharp. In Section~\ref{subsec:BHY} we prove Conjectures~7 and~34 of
Bang-Jensen, Havet, and Yeo~\cite{BHY}, and in Section~\ref{subsec:LZ}
we answer Problems~2 and~3 of Liu and Zhou~\cite{LZ}.

\section{Preliminaries}\label{sec:prelim}

By the directed Euler tour criterion, a digraph of order at least two is
supereulerian if and only if it has a weakly connected balanced spanning
subdigraph. For an arc $f$ from $u$ to $v$, written $u\to v$, we set
$\tail(f)=u$ and $\head(f)=v$. We identify a trail with its arc set when convenient.

To motivate the proof, let $T$ be a spanning trail from $s$ to $p$ in a
digraph $H$ satisfying the hypothesis of Theorem~\ref{thm:main}, where
$s\ne p$. Call an arc of $H$ \emph{unused} if it does not belong to $T$.
Let $R$ consist of $p$ and all vertices reachable from $p$ by unused arcs.
If $s\in R$, an unused path from $p$ to $s$ closes $T$.
Otherwise, put $S=V(H)\setminus R$. All arcs from $R$ to $S$ belong to $T$.
Since $T$ leaves $S$ once more than it enters $S$, it uses at least
$\lambda(H)+1$ arcs from $S$ to $R$.

Suppose we can reroute the arcs with tails in $S$ to balance all vertices of
$S$ while retaining the heads of the arcs from $S$ to $R$ except for one
occurrence of a vertex $y\in R$. Adding an unused path from $p$ to $y$ in $R$ then restores
balance everywhere. The difficulty is to preserve connectivity.

Let $B$ be the vertex set of the weak component of the rerouted subdigraph
on $S$ containing the original tail of the omitted arc.
Any arc from $y$ to $B$ already belongs to $T$ and keeps $B$ connected to $y$.
Alternatively, suppose a retained arc joins $B$ to $z\in R$ and $z\to y$
is an arc of $H$. If $z\to y$ is unused, take an unused path from $p$ to $z$
and append $z\to y$. If it is used, any unused path from $p$ to $y$ suffices.
In either case $B$ remains connected to $y$ through $z$.

Fix a digraph $G$. For $F\subseteq A(G)$ and $X\subseteq V(G)$, write
$F[X]$ for the arcs of $F$ with both ends in $X$ and $F_X$ for those
with tail in $X$. Consider the digraph $(X,F[X])$ on $X$ with arc set
$F[X]$. The vertex sets of its weak components, including isolated vertices,
are the \emph{components of $F$ on $X$}. We say that $F$ is
\emph{connected on $X$} if $(X,F[X])$ is weakly connected.
For $y\in V(G)\setminus X$, let $m_F(X,y)$ count the arcs of $F$ from
$X$ to $y$, with multiplicity.

For $v\in V(G)$, let $d_F^+(v)$ and $d_F^-(v)$ count the arcs of $F$ leaving
and entering $v$, respectively. When $F=A(G)$, we write $d_G^+(v)$ and
$d_G^-(v)$ instead. The degree difference vector $\partial F$ on $V(G)$
is defined by \mbox{$(\partial F)(v)=d_F^+(v)-d_F^-(v)$}.

For a vertex set $W$, let $\mathbb Z_{\ge0}^{W}$ denote the set of nonnegative
integer vectors indexed by $W$. For a vector $b$ on $W$, write $b(v)$ for
its entry at $v$. For $X\subseteq W$, let $b|_X$ denote the restriction of
$b$ to $X$ and put $b(X)=\sum_{v\in X}b(v)$. We write $0$ for the zero
vector and $\unit v$ for the unit vector with entry $1$ at $v$ and $0$ elsewhere.

Let $\varnothing\ne U\subseteq V(G)$ and suppose that every arc of $F$ has
its tail in $U$. An \emph{exit} is an arc of $F$ with head outside $U$.
Write $E=F\setminus F[U]$ for the set of exits and $Y$ for the set of their
heads. Two exits with a common head need not have their tails in the same
component of $F$ on $U$.

When replacing $F$, we allow components to merge. An exit may change its tail provided that its head is unchanged and its old and new tails lie in the same resulting component.

Let $\er$ be a binary relation on $Y$. We write $y\er z$ for $(y,z)\in\er$
and require that
\begin{equation}\label{eq:rel}
 y\er y\quad (y\in Y),\qquad y\er z\ \text{or}\ z\er y
 \quad\text{whenever }y,z\in Y\text{ are adjacent in }G.
\end{equation}
The direction of the relation need not agree with the direction of an arc of $G$.

\begin{definition}\label{def:eligible}
Let $B\subseteq U$. An exit $e\in E$ with tail in $B$ and head $y$ is
\emph{eligible in $B$} if at least one of the following holds.\\
{\rm (i)} Some arc of $G$ goes from $y$ to $B$.\\
{\rm (ii)} An exit $f\in E\setminus\{e\}$ with tail in $B$ has head $z$ satisfying $y\er z$.
\end{definition}

The next lemma explains how the two independence parameters enter the proof.

\begin{lemma}\label{lem:eligible}
Let $k$ be a positive integer and suppose that $\min\{\alpha(G),\ind(G)-1\}\le k$.
For every $B\subseteq U$, any $k+1$ exits with tails in $B$ include an exit
eligible in $B$.
\end{lemma}
\begin{proof}
Suppose that none of the $k+1$ exits is eligible in $B$. By~\eqref{eq:rel}
and Definition~\ref{def:eligible}(ii), their heads are distinct and pairwise
nonadjacent. Let $Z$ be the set of these heads. By Definition~\ref{def:eligible}(i),
no arc goes from $Z$ to $B$. Choose $x\in B$. Since $Z\cap B=\varnothing$,
the set $Z\cup\{x\}$ has $k+2$ vertices and induces no directed $2$-cycle.
Thus $\alpha(G)\ge k+1$ and $\ind(G)\ge k+2$, a contradiction.
\end{proof}

\section{Proof of the main result}\label{mainresult}

Let $G,U,F,E$ and $\er$ be as in Section~\ref{sec:prelim}. In the inductive argument, $b(v)$ counts the arcs entering $v\in U$ from vertices set aside at earlier steps. To balance $v$, the arcs with tails in $U$ must contribute
$b(v)$ units of excess outdegree. Initially there is one additional unit at some vertex $s\in U$.
Summing over $U$ gives $b(U)+1$ exits, so removing this unit requires omitting
one exit.

\begin{lemma}\label{lem:exit}
Let $k$ be a positive integer such that
\mbox{$\min\{\alpha(G),\ind(G)-1\}\le k$}.
Suppose that some exit is eligible in $U$ and that there exist $s\in U$ and
$b\in\mathbb Z_{\ge0}^{U}$ such that
\begin{align}
 (\partial F)|_U&=b+\unit s, \label{eq:excess}\\
 b(X)+\degm{G[U]}{X}&\ge k \qquad(\varnothing\ne X\subsetneq U). \label{eq:cut}
\end{align}
Then there exist $F^*\subseteq A(G)$ with all tails in $U$ and an exit $e\in E$ satisfying the following conditions.
\begin{enumerate}[label=\textup{(\alph*)},itemsep=2pt,topsep=4pt]
\item $(\partial F^*)|_U=b$.
\item Each component of $F$ on $U$ is contained in a component of $F^*$ on $U$.
\item For every component $B$ of $F^*$ on $U$ and every $y\notin U$,
\begin{equation}\label{eq:match}
                  m_{F^*}(B,y)=m_{F\setminus\{e\}}(B,y).
\end{equation}
\item The exit $e$ is eligible, with respect to $E$ and $\er$, in the component
of $F^*$ on $U$ containing $\tail(e)$.
\end{enumerate}
\end{lemma}

We call $e$ the \emph{omitted exit}. Condition~\eqref{eq:match} is equivalent
to a bijection from $E\setminus\{e\}$ to the exits of $F^*$ preserving heads and
keeping the two tails of each matched pair in the same component of $F^*$ on $U$.
Indeed, we can match the exits separately for each pair $(B,y)$. The omission
refers to this matching. Even $e$ itself could occur in $F^*$ as the replacement
of a different exit with the same head.

\begin{proof}[Proof of Lemma~\ref{lem:exit}]
We proceed by induction on the pair
\begingroup\postdisplaypenalty=10000
\[
 \bigl(\abs U,\,\text{number of components of } F\text{ on } U\bigr)
\]
\endgroup
in lexicographic order. If $\abs U=1$, deleting any eligible exit proves the
assertion. Let $\abs U\ge2$ and assume the lemma for all smaller pairs.

Let $C$ be the component of $F$ on $U$ containing $s$, let $L=F[C]$, and let
$P$ consist of the exits of $F$ with tails in $C$. We write $\ud$ for
disjoint union. Since no arc of $F$ joins $C$ and $U\setminus C$, we have
$F_C=L\ud P$. Summing~\eqref{eq:excess} over $C$ gives
\begin{equation}\label{eq:count}
                  \abs P=b(C)+1.
\end{equation}

We either eliminate the excess in $C$ or transfer it to another component
by adding an arc entering $C$. In the latter case the two components merge,
and we can apply induction without decreasing $\abs U$.

It suffices to find an arc set $K$ connected on $C$, with tails in $C$ and
heads in $C\cup(V(G)\setminus U)$, satisfying (A) or (B) below. We count exit
heads with multiplicity.
\begin{enumerate}[label=\textup{(\Alph*)},itemsep=2pt,topsep=4pt]
\item $(\partial K)|_C=b|_C$, and the exit heads of $K$ are those of
$P\setminus\{h\}$ for some $h\in P$ eligible in $C$.
\item $(\partial K)|_C=b|_C+\unit v$ for the head $v$ of some arc $a\to v$
from $U\setminus C$ to $C$, and the exit heads of $K$ are those of $P$.
\end{enumerate}

In (A), replacing $F_C$ by $K$ gives the conclusion with $e=h$. Indeed, $C$
remains a component, and everything with tail outside $C$ is unchanged.

In (B), make the same replacement and insert the arc $a\to v$. This arc was
absent from $F$ and has tail outside $C$, so it is available. The resulting
arc set $F'$ satisfies
\[
                         (\partial F')|_U=b+\unit a.
\]
The new arc joins $C$ to the component containing $a$, and no component has
split. Thus the second induction parameter decreases. The multiset of exit heads
is unchanged, so some exit is still eligible in $U$. The cut condition depends
only on $G[U]$ and $b$. We may therefore apply induction to $F'$ with the same
relation $\er$ and with $a$ in place of $s$.

To see that the conclusion for $F'$ gives the conclusion for $F$, match the
exits of $F$ to those of $F'$ by head, leaving all exits with tails outside
$C$ fixed. Each pair of tails lies in one component of $F'$ on $U$ and hence
in one final component. Compose this matching with the matching supplied by
induction, omitting the preimage of the exit omitted there. If eligibility was
witnessed by an arc from the omitted head, that arc still enters the same final
component. If it was witnessed by a second exit, the preimage of that exit is
a witness for the original exit set. This verifies both~\eqref{eq:match} and
part~(d) of the lemma.

We treat (A) and (B) together. Let $q$ denote the starting vertex of a
trail, $P_0$ the set of exits to retain, and $\beta$ the desired vector of
degree differences on $C$. For each exit $h\in P$ eligible in $C$, set
$q=\tail(h)$, $P_0=P\setminus\{h\}$, and $\beta=b|_C$.
For each arc $a\to v$ of $G$ from $U\setminus C$ to $C$, set
$q=v$, $P_0=P$, and $\beta=b|_C+\unit v$.

At least one choice exists. If $C=U$, this follows from the eligibility
hypothesis. If $C\ne U$ and no arc of $G$ goes from $U\setminus C$ to $C$,
then
$\degm{G[U]}{C}=0$. Thus~\eqref{eq:cut} and~\eqref{eq:count} imply
$\abs P\ge k+1$. By Lemma~\ref{lem:eligible}, some exit is
eligible in $C$.

Write $G[C]-L$ for the digraph obtained from $G[C]$ by deleting the arcs of
$L$. Let $J$ be the arc set of a trail from $q$ to $r$ in $G[C]-L$, possibly
of length zero. The arc set
\[
                         M=L\ud J\ud P_0
\]
is connected on $C$, since it contains $L$. In either case, we have
$(\partial(L\cup P_0))|_C=\beta+\unit s-\unit q$. Adding the trail therefore gives
\begin{equation}\label{eq:trail}
                  (\partial M)|_C=\beta+\unit s-\unit r.
\end{equation}
If $r=s$, then $K=M$ satisfies (A) when we choose an eligible exit $h$
and (B) when we choose an arc $a\to v$ from $U\setminus C$ to $C$.

Let $R$ consist of all possible starting vertices $q$ and all vertices
reachable from them in $G[C]-L$. We may assume $s\notin R$. Put $S=C\setminus R$,
so $s\in S$ and both $R$ and $S$ are nonempty.

Two facts about arcs entering $S$ will be used throughout the proof.
\begin{equation}\label{eq:enter}
\begin{aligned}
 &\text{Every arc of }G\text{ from }R\text{ to }S\text{ belongs to }L.\\
 &\text{No arc of }G\text{ goes from }U\setminus C\text{ to }S.
\end{aligned}
\end{equation}
An unused arc from $R$ to $S$ would extend reachability to its head, and the
head of an arc from $U\setminus C$ to $S$ would itself be a starting vertex.
Moreover, all arcs of $J$ have both ends in $R$, and any exit in $P\setminus P_0$
has its tail in $R$. Hence
\begin{equation}\label{eq:invariant}
                  M_S=F_S\qquad\text{for every choice of }M.
\end{equation}
This equality allows us to postpone the choice of the trail until after applying
induction on $S$.

\begin{claim}\label{cl:trail}
For any arc $z\to y$ with $z,y\in R$, we can choose the starting vertex and
the trail in~\eqref{eq:trail} so that $r=y$ and $z\to y$ belongs to $L\cup J$.
\end{claim}
\begin{proof}[Proof of Claim~\ref{cl:trail}]
If $z\to y$ belongs to $L$, take any path in $G[C]-L$ from a starting vertex
to $y$. Otherwise, take a path in $G[C]-L$ from a starting vertex to $z$ and
append $z\to y$. Since the path has no repeated vertex, it has used no arc
out of $z$. Appending the arc gives a trail even if $y$ occurred earlier on the path.
\end{proof}

We next verify the induction hypotheses with $S$ in place of $U$ and $F_S$ in place of $F$.
For each $u\in S$, define
\[
                           b'(u)=b(u)+m_{A(G)}(R,u).
\]
When we pass from $F$ to $F_S$, we lose precisely the incoming arcs at vertices
of $S$ whose tails lie in $R$. By~\eqref{eq:enter} these comprise all arcs of
$G$ from $R$ to $S$. Hence
\begin{equation}\label{eq:subexcess}
                         (\partial F_S)|_S=b'+\unit s.
\end{equation}
For every nonempty $X\subseteq S$, the second part of~\eqref{eq:enter} gives
\begin{equation}\label{eq:subcut}
 b'(X)+\degm{G[S]}{X}=b(X)+\degm{G[U]}{X}\ge k.
\end{equation}
In particular, this holds for $X=S$, since $S$ is a proper subset of $U$.
Summing~\eqref{eq:subexcess} over $S$ and applying~\eqref{eq:subcut} with $X=S$,
we see that $F_S$ has $b'(S)+1\ge k+1$ exits from $S$.

Until we return to $C$, an exit means an arc of $F_S$ leaving $S$. There are
two kinds. The \emph{old exits} are the arcs of $P$ with tails in $S$. The
\emph{new exits} are the arcs of $L$ from $S$ to $R$. Their heads lie outside
$U$ and in $R$, respectively. The distinction matters because a new exit is
an internal arc of the connected subdigraph we are constructing on $C$.

We now choose a relation $\er'$ on the exit heads for $S$. For a new exit, we
want a witnessing exit to supply a connection back to its head inside $C$.
For this reason a new head can use only another new head as a witness. We
define the relation by the following rules.
\begin{enumerate}[label=\textup{(\roman*)},itemsep=2pt,topsep=4pt]
\item On old heads, keep $\er$.
\item For new heads $y,z$, put $y\er' z$ if and only if $y=z$ or there is
an arc $z\to y$ in $G$.
\item For an old head $y$ and a new head $z$, put $y\er' z$ if and only if
$y$ and $z$ are adjacent in $G$. The reverse relation $z\er' y$ never holds
for such a pair.
\end{enumerate}

These rules satisfy~\eqref{eq:rel}. Since the ambient digraph is still $G$,
Lemma~\ref{lem:eligible} applies to the $b'(S)+1$ exits and the relation $\er'$.
Hence at least one exit is eligible in $S$.

As $\abs S<\abs U$, the induction hypothesis now gives an arc set $N$ with
all tails in $S$ and
\[
                           (\partial N)|_S=b'.
\]
Every component of $(S,F[S])$ is contained in a component of $(S,N[S])$.
Let $e$ be the omitted exit of $F_S$, write $y=\head(e)$, and let $B$ be
the component of $(S,N[S])$ containing $\tail(e)$. Then $e$ is eligible in
$B$ with respect to the exits of $F_S$ and the relation $\er'$. Fix a matching
of the other exits of $F_S$ to the exits of $N$ as in~\eqref{eq:match}.
In particular, the two tails of every matched pair are connected within $(S,N[S])$.

For a choice of $M$ in~\eqref{eq:trail}, replace $F_S$ by $N$.
By~\eqref{eq:invariant} the resulting arc set is the disjoint union
\[
                    K=(M\setminus F_S)\ud N=M_R\ud N.
\]
The two sets have tails in $R$ and $S$, respectively. Every arc of $G$ from
$R$ to $S$ is retained, so the added term in $b'$ cancels and
$(\partial K)|_S=b|_S=\beta|_S$. The last equality holds because any extra
unit in $\beta$ is at a starting vertex in $R$.

At vertices of $R$ the outdegrees are unchanged. By the exit matching, the
only possible change in their indegrees is a decrease of one at $y$ when $e$
is new. As $s\in S$ and $r\in R$, equation~\eqref{eq:trail} gives
\begin{equation}\label{eq:balance}
 (\partial K)|_C=
 \begin{cases}
 \beta-\unit r+\unit y & \text{if }e\text{ is new},\\
 \beta-\unit r & \text{if }e\text{ is old}.
 \end{cases}
\end{equation}
Every arc of $M[C]$ with tail in $R$ remains in $K$. By part~(b) of the
induction hypothesis the ends of each arc of $M[S]$ remain connected in
$(S,N[S])$. For a matched new exit, its tail is connected in $(S,N[S])$ to the
tail of its replacement, which has the same head. As $(C,M[C])$ is connected,
only the omitted exit can affect connectivity, and only if it is new.

\smallskip\noindent{\bfseries Case 1.} The omitted exit $e$ is new.
Here $y\in R$. We must connect $B$ to $y$ and choose the endpoint $r=y$
in~\eqref{eq:balance}.

If an arc goes from $y$ to $B$, it is retained by~\eqref{eq:enter}, so any
trail in~\eqref{eq:trail} ending at $y$ suffices. Otherwise eligibility in $B$
gives a second exit $f$ with tail in $B$ and head $z$ such that $y\er' z$.
By the choice of $\er'$, the exit $f$ is new. Its replacement joins $B$ to $z$.
If $z=y$, again we may take any trail ending at $y$. If $z\ne y$, rule~(ii)
gives an arc $z\to y$. By Claim~\ref{cl:trail} we can choose a trail ending at
$y$ with this arc in $L\cup J$. The arc has both ends in $R$ and is therefore
retained in $K$, joining $z$ to $y$.

Thus $K$ is connected on $C$ and $(\partial K)|_C=\beta$ by~\eqref{eq:balance}.
All old exits of $F_S$ are matched, so $K$ has the exit heads of $P_0$ with
their multiplicities, giving (A) or (B).

\smallskip\noindent{\bfseries Case 2.} The omitted exit $e$ is old.
Here $y\notin U$, so $K$ is already connected on $C$.

Since $\tail(e)\in S$, the exit $e$ was not eligible in $C$ for the original
relation $\er$. Otherwise its tail would have been a starting vertex and hence
in $R$. In particular, no arc goes from $y$ to $C$. Nor can the eligibility of
$e$ in $B$ be witnessed by another old exit, since $B\subseteq C$ and the
relation on old heads was unchanged. Hence rule~(iii) gives a new exit with
head $z\in R$ adjacent to $y$. As $y$ sends no arc to $C$, there is an arc $z\to y$.

No arc $z\to y$ belongs to $P$. Indeed, it would be a second exit of $P$ with
head $y$, making $e$ eligible in $C$ by reflexivity. Choose a trail
in~\eqref{eq:trail} ending at $z$ and add $z\to y$ to $K$. This arc is
available because $P_0\subseteq P$, the trail lies in $C$, and all tails of $N$
are in $S$. It restores the missing occurrence of $y$ and cancels the term
$-\unit z$ in~\eqref{eq:balance}. Hence the augmented arc set is connected on $C$, has degree
difference vector $\beta$ there and has the exit heads of $P_0$ with their
multiplicities. This gives (A) or (B) and completes the induction.
\end{proof}

We now apply Lemma~\ref{lem:exit} with one exit. Adding this exit at the terminal
vertex of a spanning open trail leaves only the initial vertex unbalanced
among the vertices of the original digraph.

\begin{proof}[Proof of Theorem~\ref{thm:main}]
We first prove sufficiency. Set $k=\min\{\alpha(D),\ind(D)-1\}$. If $k=0$, then $\ind(D)=1$,
so every two distinct vertices form a directed $2$-cycle and $D$ has a Hamilton
cycle. Assume $k\ge1$ and suppose that $D$ has no spanning closed trail.

Add missing arcs one at a time until a spanning closed trail first appears.
This process terminates since the complete symmetric digraph has a Hamilton cycle.
Let $H$ be the digraph immediately before the last addition. Adding arcs cannot
increase either $\alpha$ or $\alpha_2$, and cannot decrease any cut size. Thus
\[
                 \min\{\alpha(H),\ind(H)-1\}\le k\le\lambda(H).
\]
The new trail uses the last arc exactly once. Write this arc as $p\to s$.
Deleting it and starting at $s$ gives a spanning trail in $H$ from $s$ to $p$.
Its arc set $T$ is weakly connected on $V(H)$ and satisfies
\[
                       \partial T=\unit s-\unit p.
\]

Form $G$ from $H$ by adjoining a vertex $w$ and both arcs between $w$ and each
vertex of $H$. Any set containing $w$ and another vertex contains a directed
$2$-cycle. Hence $\alpha(G)=\alpha(H)$ and $\ind(G)=\ind(H)$. Take
\[
                  U=V(H),\qquad F=T\cup\{p\to w\},\qquad b=0.
\]
The arc $p\to w$ cancels the deficit at $p$, so $(\partial F)|_U=\unit s$
as required in~\eqref{eq:excess}. Since $G[U]=H$, for every nonempty proper
subset $X$ of $U$ we have
\[
 b(X)+\degm{G[U]}{X}=\degm{H}{X}\ge\lambda(H)\ge k.
\]
This verifies~\eqref{eq:cut}. Take the reflexive relation on the singleton
$\{w\}$. The sole exit $p\to w$ is eligible in $U$ by
Definition~\ref{def:eligible}(i), since $w$ sends an arc to $U$.

Apply Lemma~\ref{lem:exit} to obtain $F^*$. By part~(a), $(\partial F^*)|_U=0$.
Since $F[U]=T$ is weakly connected on $U$, part~(b) implies that $(U,F^*[U])$
is weakly connected. The omitted exit must be $p\to w$. By~\eqref{eq:match},
\[
            m_{F^*}(U,w)=m_{F\setminus\{p\to w\}}(U,w)=0.
\]
Thus all arcs of $F^*$ belong to $H$, so $(U,F^*)$ is a spanning Eulerian
subdigraph of $H$. This contradicts the choice of $H$.

\smallskip
\noindent\emph{Sharpness.}
Fix integers $1\le a\le b$ with $b\ge2$ and let $m=\min\{a,b-1\}$.
We construct a digraph $D'$ without parallel arcs in which a spanning closed trail
would have to enter a vertex $y$ of outdegree $m-1$ at least $m$ times.

Take $b$ pairwise disjoint sets $V_0,V_1,\ldots,V_{b-1}$ of size $m$ each.
Make each $V_i$ induce a complete symmetric digraph. Fix $y\in V_0$ and
put $X=V_0\setminus\{y\}$. Add all arcs from $X$ to each $V_i$ with $i\ge 1$
and all arcs from each such $V_i$ to $y$. For $m<i\le b-1$ and $1\le j<i$,
add all arcs from $V_i$ to $V_j$. If $a=b$, choose $v_i\in V_i$ for
$1\le i\le b-1$ and delete the arcs $v_i\to y$. There are no other arcs.

Every directed $2$-cycle lies within a single set $V_i$, and any two
distinct vertices in the same set form a directed $2$-cycle. Thus
$\alpha_2(D')=b$. If $a=b$, then $\{y,v_1,\ldots,v_{b-1}\}$ is independent,
so $\alpha(D')=b=a$. If $a<b$, then $m=a$. Every vertex outside
$V_1\cup\cdots\cup V_m$ is adjacent to every other vertex, and there are
no arcs between distinct sets among $V_1,\ldots,V_m$. Hence $\alpha(D')=m=a$.

A cut splitting some $V_i$ into parts of sizes $s$ and $m-s$ has at least
$s(m-s)\ge m-1$ arcs in each direction. For any other nontrivial cut,
the side disjoint from $V_0$ is a nonempty union of sets $V_i$ with $i\ge1$.
Each such $V_i$ receives $m(m-1)$ arcs from $X$ and sends at least $m-1$
arcs to $y$. Thus $\lambda(D')\ge m-1$, and equality follows from
$d_{D'}^+(y)=m-1$.

For $1\le i\le m$, every arc leaving $V_i$ has head $y$. A spanning
closed trail must leave each of these $m$ sets at least once. It must
therefore enter $y$ at least $m$ times and leave $y$ equally often.
Since $d_{D'}^+(y)=m-1$, this would force the trail to repeat an arc.
Hence $D'$ is not supereulerian. The construction gives $\lambda(D')=a-1$
if $a<b$ and $\lambda(D')=a-2$ if $a=b$.
\end{proof}

\section{Applications}\label{sec:applications}

\subsection{Spanning closed trails after arc deletions in semicomplete digraphs}\label{subsec:BHY}

Bang-Jensen, Havet, and Yeo~\cite{BHY} proposed two conjectures on spanning
closed trails after the deletion of prescribed arcs. A digraph is
\emph{semicomplete} if every two distinct vertices are adjacent, and
\emph{$t$-arc-strong} if its arc-connectivity is at least $t$.
We exclude parallel arcs throughout this subsection.

\begin{conjecture}[{Bang-Jensen, Havet, and Yeo~\cite[Conjecture~7]{BHY}}]\label{conj:BHY}
Let $k\ge0$ be an integer. If $D$ is a $(k+1)$-arc-strong semicomplete
digraph and $Z\subseteq A(D)$ has size $k$, then $D-Z$ contains a
spanning Eulerian subdigraph, or equivalently, a spanning closed directed
trail.
\end{conjecture}

Bang-Jensen, D\'epr\'es, and Yeo~\cite{BDY} showed that
$\lceil(6k+1)/5\rceil$-arc-connectivity suffices, settling the conjecture
for $k\le4$. We prove Conjecture~\ref{conj:BHY}, also stated as
Conjecture~6.17 in~\cite{BJ}, in the following equivalent form.

\begin{corollary}\label{cor:deletion}
For every strongly connected semicomplete digraph $D$ of order at least
two, the minimum number of arcs whose deletion leaves a nonsupereulerian
digraph is $\lambda(D)$.
\end{corollary}
\begin{proof}
Deleting all arcs of a minimum cut destroys strong connectivity.
Conversely, let $Z\subseteq A(D)$ with $\abs Z=k<\lambda(D)$, and put
$H=D-Z$ and $r=\lambda(H)$. Then $r\ge1$. If $\alpha(H)\le r$, the
result follows from Theorem~\ref{thm:main}. Thus we may assume that
$\alpha(H)\ge r+1$.

Let $I$ be a maximum independent set of $H$ and let $X$ be a nonempty
proper subset of $V(H)$ with $\degm{H}{X}=r$. Put $Y=V(H)\setminus X$,
$i=\abs{I\cap X}$ and $j=\abs{I\cap Y}$.

At least $k+1-r$ arcs of $Z$
enter $X$, leaving at most $r-1$ other arcs in $Z$. Since $D$ is
semicomplete, each pair of vertices of $I$ on the same side of the cut
accounts for at least one of these other arcs. Hence
\[
 r-1\ge\binom{i}{2}+\binom{j}{2}\ge i+j-2=\alpha(H)-2\ge r-1.
\]
Equality holds throughout. Thus $\alpha(H)=r+1$ and $i,j\in\{1,2\}$,
since $\binom{m}{2}=m-1$ only for $m=1,2$. In particular,
$r\in\{1,2,3\}$, and in each case every maximum independent set meets
both sides of every minimum cut. The pairs counted above account for all
$r-1$ arcs of $Z$ that do not enter $X$, so no arc of $Z$ goes from $X$ to $Y$.

We first obtain a spanning trail in $H$. Fix $I$ and choose vertices $p$
and $s$ of maximum and minimum outdegree in $D[I]$, respectively.
Since all arcs of $D[I]$ belong to $Z$, each pair with one vertex in
$I\cap Y$ and the other in $I\cap X$ is joined only by an arc directed
towards $X$. In $D[I]$ each vertex of $I\cap Y$ therefore has outdegree
at least $i$, while each vertex of $I\cap X$ has outdegree at most $i-1$.
Hence $p\in Y$ and $s\in X$ for every such $X$. Restoring the single
arc $p\to s$ increases the size of every minimum cut by one, giving a
digraph $H'$ with
\[
 \lambda(H')\ge r+1=\alpha(H)\ge\alpha(H').
\]
By Theorem~\ref{thm:main}, $H'$ has a spanning closed trail. If it avoids
$p\to s$, we are done. Otherwise, deleting $p\to s$ from the trail gives
a spanning $(s,p)$-trail $T$ in $H$.

To close $T$, we replace the bound on $\min\{\alpha(G),\ind(G)-1\}$
and~\eqref{eq:cut} in Lemma~\ref{lem:exit} by
\begin{equation}\label{eq:localcut}
 b(X)+\degm{G[U]}{X}\ge\alpha(G-X)
 \qquad(\varnothing\ne X\subsetneq U),
\end{equation}
where $G-X=G[V(G)\setminus X]$. All other hypotheses of Lemma~\ref{lem:exit}
remain unchanged. Indeed, among any $\alpha(G-X)+1$
arcs leaving $X$, two have the same head or adjacent heads. If these arcs
are exits, one of the two is eligible in $X$ by~\eqref{eq:rel} and
Definition~\ref{def:eligible}(ii).
This replaces both uses of Lemma~\ref{lem:eligible} in the induction.
For $C\ne U$ with no arc from $U\setminus C$ to $C$, we have
$\abs P=b(C)+1>\alpha(G-C)$ by~\eqref{eq:count} and~\eqref{eq:localcut}.
For the induction on $S$,~\eqref{eq:subcut} gives
\[
 b'(X)+\degm{G[S]}{X}=b(X)+\degm{G[U]}{X}\ge\alpha(G-X)
 \qquad(\varnothing\ne X\subseteq S).
\]
For $X=S$, this and~\eqref{eq:subexcess} give $b'(S)+1>\alpha(G-S)$
exits from $S$. For $X\subsetneq S$, we obtain~\eqref{eq:localcut}
for the induction on $S$. The step that merges
two components leaves $G$, $U$ and $b$ unchanged. This proves the
refinement.

As in the proof of Theorem~\ref{thm:main}, adjoin a vertex $w$ to $H$
with both arcs between $w$ and every vertex of $H$ to form $G$. Take
$U=V(H)$, $F=T\cup\{p\to w\}$ and $b=0$. For every nonempty proper
subset $X$ of $U$, we have $\alpha(G-X)=\alpha(H-X)$. If
$\degm{H}{X}=r$, then $\alpha(H-X)\le r$ since every maximum independent
set of $H$ meets $X$. Otherwise $\degm{H}{X}\ge r+1=\alpha(H)$.
In either case $\degm{H}{X}\ge\alpha(G-X)$, as required by~\eqref{eq:localcut}.
Also $(\partial F)|_U=\unit s$, and the sole exit $p\to w$ is eligible
since $w$ sends an arc to $U$. The refined lemma now gives an arc set
$F^*$ balanced and connected on $U$. By~\eqref{eq:match}, no arc of
$F^*$ enters $w$, so $F^*\subseteq A(H)$. Hence $H$ contains a spanning
closed directed trail, as required.
\end{proof}

The second conjecture imposes no lower bound on the arc-connectivity.

\begin{conjecture}[{Bang-Jensen, Havet, and Yeo~\cite[Conjecture~34]{BHY}}]\label{conj:algorithm}
For each fixed positive integer $k$, there is a polynomial-time algorithm
that, given a semicomplete digraph $D$ and a set $Z$ of $k$ arcs of $D$,
decides whether $D-Z$ is supereulerian.
\end{conjecture}

Call a vertex \emph{universal} if it is adjacent to every other vertex.
Only the ends of the deleted arcs can fail to be universal in $D-Z$.
Thus the following result with $b=2k$ proves Conjecture~\ref{conj:algorithm}.

\begin{corollary}\label{cor:algorithm}
For each fixed nonnegative integer $b$, supereulerianity can be decided
in polynomial time for digraphs of order at least two with at most $b$
nonuniversal vertices.
\end{corollary}
\begin{proof}
Let $H$ be such a digraph and $B$ its set of nonuniversal vertices. Reject $H$ if it
is not strongly connected. If $B=\varnothing$, then $\alpha(H)=1$ and
Theorem~\ref{thm:main} applies. Otherwise $2\le\abs B\le b$, since
both ends of any nonadjacent pair lie in $B$.

We claim that $H$ is supereulerian if and only if it has a closed trail
containing $B$. To prove sufficiency, choose such a trail $T$ with as many
vertices as possible. Suppose that $W=V(H)\setminus V(T)$ is nonempty.
If $v\in W$ receives an arc from $T$ and sends an arc to $T$, then
$u\to v\to u'$ for some consecutive vertices $u,u'$ of $T$. Indeed,
otherwise, starting at a vertex sending an arc to $v$, each successive
vertex on $T$ must also send an arc to $v$ and receive none from $v$,
since $v$ is universal. Replacing $u\to u'$ by $u\to v\to u'$ contradicts
the choice of $T$.

Thus each vertex of $W$ either sends arcs to all of $V(T)$ or receives
arcs from all of $V(T)$, but not both. Fix $t\in V(T)$. The digraph
$H[W\cup\{t\}]$ is semicomplete. It is also strongly connected.
For each $v\in W$, take shortest paths from $V(T)$ to $v$ and from
$v$ to $V(T)$. By the preceding observation we may replace their ends
in $V(T)$ by $t$. By Theorem~\ref{thm:main}, $H[W\cup\{t\}]$ has a
spanning closed trail. It meets $T$ only at $t$, so their union is
connected, balanced and spanning, a contradiction.

Enumerate the cyclic orderings $v_1,\ldots,v_s$ of $B$. For each ordering,
test whether there are pairwise arc-disjoint $(v_i,v_{i+1})$-paths for
$1\le i\le s$, where $v_{s+1}=v_1$. Such paths concatenate to a closed
trail through $B$. Conversely, mark one occurrence of each vertex of $B$
on such a trail and shorten the segments between successive marks to
paths. The paths are arc-disjoint even though they may share vertices.
Since $s\le b$ and $\alpha(H)\le b$, the algorithm of Fradkin and
Seymour~\cite{FS} performs each test in polynomial time. There are at most
$(b-1)!$ orderings to test when $B\ne\varnothing$.
\end{proof}

\subsection{Sharp arc-connectivity conditions for supereulerianity}\label{subsec:LZ}

Problems~2 and~3 of Liu and Zhou~\cite{LZ} concern sharp arc-connectivity
conditions for supereulerianity in terms of $\ind(D)$ and $\alpha(D)$,
respectively.

For digraphs without parallel arcs, Liu, Zhao, Yang, and Lai~\cite{LZYL}
characterized supereulerianity when $\ind(D)=3$ and $\lambda(D)\ge1$.
Liu and Zhou~\cite{LZ} treated the case $\ind(D)=4$ and $\lambda(D)\ge2$
and posed the following problem.

\begin{problem}[{Liu and Zhou~\cite[Problem~2]{LZ}}]\label{prob:LZ}
Let $a\ge5$ be an integer and let $D$ be a digraph without parallel arcs
with $\ind(D)=a$.
\begin{enumerate}[label=\textup{(\roman*)},itemsep=2pt,topsep=3pt]
\item Characterize the nonsupereulerian digraphs $D$ with $\lambda(D)\ge a-2$.
\item Is $D$ necessarily supereulerian if $\lambda(D)\ge a-1$?
\end{enumerate}
\end{problem}

The \emph{symmetric core} of $D$ is the spanning subdigraph consisting
of all arcs on directed $2$-cycles~\cite{LYLZ,LZ}. Let $\mathcal C$ be the family
of vertex sets of its weak components, including isolated vertices.
Let $Q$ be the simple undirected graph on $\mathcal C$ in which two
members are adjacent if some arc of $D$ joins them. The following
theorem answers both parts of Problem~\ref{prob:LZ}.

\newpage
\begin{theorem}\label{thm:exceptions}
Let $D$ be a digraph without parallel arcs with $\ind(D)=a\ge5$ and
$\lambda(D)\ge a-2$. Then $D$ is nonsupereulerian if and only if the
following hold.
\begin{enumerate}[label=\textup{(\roman*)},itemsep=2pt,topsep=3pt]
\item Each member of $\mathcal C$ induces a complete symmetric digraph
and $Q$ is a star with center $C$ and $a-1$ leaves $L_1,\ldots,L_{a-1}$.
\item $\abs C=a-1$ and, after possibly reversing all arcs, there is a
vertex $c\in C$ such that every arc from $C$ to $V(D)\setminus C$ has
tail $c$ and no arc from $V(D)\setminus C$ has head $c$.
\end{enumerate}
In particular, if $\lambda(D)\ge a-1$, then $D$ is supereulerian.
\end{theorem}
\begin{proof}
If $\lambda(D)\ge a-1$, then
$\min\{\alpha(D),\ind(D)-1\}\le a-1\le\lambda(D)$, so the last assertion
follows from Theorem~\ref{thm:main}. This argument also applies to
digraphs with parallel arcs.

Suppose that \textup{(i)} and \textup{(ii)} hold. Since reversing all arcs
preserves supereulerianity, we may assume that every arc leaving $C$
has tail $c$ and no arc entering $C$ has head $c$.
A spanning closed trail must enter each $L_i$ from $c$. It must therefore leave $c$ at least $a-1$
times, although $c$ has indegree $a-2$. This is impossible.

Conversely, suppose $D$ is nonsupereulerian. Set $r=\lambda(D)$.
By Theorem~\ref{thm:main}, $r=a-2$ and $\alpha(D)\in\{a-1,a\}$.
Both values of $\alpha(D)$ occur, as the construction at the end of
Section~\ref{mainresult} shows. Put $t=\abs{\mathcal C}$.
Choosing one vertex from each member of $\mathcal C$ gives a set
inducing no directed $2$-cycle, so $t\le a$. Also $Q$ is connected.

Suppose a balanced arc set on $V(D)$ connects all members of
$\mathcal C$ after each member is contracted to a vertex. If this arc
set is not connected on $V(D)$, some directed $2$-cycle of $D$ joins two
of its weak components. Otherwise each member of $\mathcal C$ lies in
one weak component, contrary to connectivity after contraction. Both
arcs of this $2$-cycle are unused. Adding them preserves balance and
reduces the number of components. Repeating this operation gives a
spanning closed trail, a contradiction.

For $F\subseteq A(D)$ let $d_F^+(X)$ count the arcs of $F$ leaving $X$.
We use the fact that $F$ is contained in a balanced arc set if and only if
\begin{equation}\label{eq:force}
 \degm D X\ge d_F^+(X)\qquad(\varnothing\ne X\subsetneq V(D)).
\end{equation}
Necessity follows by summing the degree differences over $X$.
For sufficiency, add a new source $s_0$ and a new sink $t_0$ to $D-F$.
For each $u\to v$ in $F$, add the arcs $s_0\to v$ and $u\to t_0$,
retaining parallel copies. Give every arc unit capacity.
Let $X$ be the set of original vertices on the sink side of an $(s_0,t_0)$-cut.
Writing $d_F^-(X)$ for the number of arcs of $F$ entering $X$, we see
that the cut has capacity
\[
 \abs F-d_F^+(X)+d_F^-(X)+\degm{D-F}X
 =\abs F+\degm D X-d_F^+(X)\ge\abs F,
\]
also for $X=\varnothing,V(D)$. By the integral max-flow min-cut theorem
there is a flow of value $\abs F$. The arcs of $D-F$ carrying flow
together with $F$ form the required balanced arc set.

If $t\le r+1$, choose one arc of $D$ for each edge of a spanning tree of
$Q$. These at most $r$ arcs satisfy~\eqref{eq:force}. The preceding two
observations give a contradiction. Thus $t=r+2=a$. Each member of
$\mathcal C$ induces a complete symmetric digraph, since two vertices in one member that do not form a directed $2$-cycle,
together with one vertex in every other member, would contradict $\ind(D)=a$.

Suppose $Q$ has two vertex-disjoint edges. Choose one arc of $D$ for
each of them and one vertex from each of the other $t-4$ members of
$\mathcal C$. These two arcs and the single vertices form $r$ disjoint
paths $P_1,\ldots,P_r$ with initial vertices $u_i$ and terminal vertices
$v_i$. Delete the two chosen arcs and add a new vertex $z$ and the
arcs $z\to v_i$ for $1\le i\le r$. Every nonempty proper subset of
$V(D)$ still has at least $r$ entering arcs, since each deleted entering
arc is replaced by a root arc with the same head. Exactly $r$ arcs
enter $V(D)$.

By Edmonds' branching theorem~\cite{E}, there are $r$ arc-disjoint
spanning out-branchings rooted at $z$. Each uses exactly one arc out
of $z$. In the branching containing $z\to v_i$, take the path from
$v_i$ to $u_{i+1}$, where $u_{r+1}=u_1$. These paths lie in $D$ and
avoid the two chosen arcs. Concatenating them with $P_1,\ldots,P_r$
in cyclic order yields a closed trail meeting every member of
$\mathcal C$, a contradiction. Thus $Q$ is a star, since a connected
simple graph of order at least four with no two disjoint edges is a star.

Write $C$ for its center and $L_1,\ldots,L_{r+1}$ for its leaves.
Let $A_i$ consist of the vertices of $C$ sending an arc to $L_i$,
and $B_i$ of those receiving an arc from $L_i$. Both are nonempty
by strong connectivity. Choose one arc between $C$ and each $L_i$
in either direction, and denote the resulting set by $F$. For every
such choice,~\eqref{eq:force} must fail. As $\abs F=r+1$,
some set $X$ with $\degm D X=r$ has all arcs of $F$ leaving it.
In particular $A_i\cap B_j=\varnothing$ for $i\ne j$, since otherwise
one could choose two arcs with a common vertex as tail of one and head
of the other.

Put $m=\abs C$. If $m\le r$, every vertex of $C$ must send and receive
an arc outside $C$, since both its indegree and its outdegree are at
least $r$. The disjointness just proved confines all external arcs at
each such vertex to a single leaf. Each of the $r+1$ leaves needs a
sender, a contradiction. Hence $m\ge r+1$.

For any choice using both directions at $C$, the corresponding set $X$
splits $C$ into two nonempty sets $P=C\cap X$ and $W=C\setminus X$.
Consequently
\[
 r=\degm D X\ge\abs P\abs W\ge m-1\ge r.
\]
Equality implies $(\abs P-1)(\abs W-1)=0$. Thus $m=r+1$, one of
$P,W$ is a singleton and the only arcs
entering $X$ go from $W$ to $P$. No leaf can be split by this cut, since it induces a complete symmetric digraph.
For $v\in A_i$, select an arc from $v$ to $L_i$ and one from $L_j$ to
$C$ for some $j\ne i$. Then $v\in P$ and $L_i\cap X=\varnothing$,
so $v\notin B_i$. Thus $\bigcup_i A_i$ and $\bigcup_i B_i$ are disjoint.

Suppose that both unions have size at least two. Choose distinct vertices
$a_i\in A_i$ and $a_j\in A_j$ with $i\ne j$, and distinct vertices
$b_h\in B_h$ and $b_\ell\in B_\ell$ with $h\ne\ell$. Such choices are
possible since all sets are nonempty and neither family consists of
copies of the same singleton. Select arcs from $L_h,L_\ell$ to
$b_h,b_\ell$, respectively, and arcs from $C$ to all remaining leaves,
using $a_i,a_j$ for their respective leaves whenever possible.
As $r+1\ge4$, both directions occur. Now $b_h,b_\ell\in W$.
Also $a_i,a_j\in P$. Indeed, each is either a selected tail or sends
an arc to a leaf contained in $X$, which no vertex of $W$ can do.
This contradicts $\min\{\abs P,\abs W\}=1$. Hence one union is a
singleton. Reversing all arcs if necessary gives~\textup{(ii)}.
\end{proof}

In 2026, Liu and Zhou~\cite{LZ} asked whether a bound on $\lambda(D)$
depending only on $\alpha(D)$ guarantees supereulerianity and, if so, how
small it can be. For each integer $a\ge2$, let $g(a)$ be the least positive
integer $k$, if it exists, such that every digraph $D$ of order at least two
with $\alpha(D)\le a$ and $\lambda(D)\ge k$ is supereulerian.
Bang-Jensen and Maddaloni~\cite{BM} gave examples showing that
$\lambda(D)=\alpha(D)-1$ does not suffice for supereulerianity
(see also~\cite{A}). The following corollary resolves Problem~3 in~\cite{LZ}.

\begin{corollary}\label{cor:sharp}
For every integer $a\ge2$, we have $g(a)=a$ even if parallel arcs are forbidden.
\end{corollary}
\begin{proof}
Theorem~\ref{thm:main} gives $g(a)\le a$. Taking $b=a+1$ in the construction
at the end of Section~\ref{mainresult} yields a nonsupereulerian digraph $D'$
with no parallel arcs, $\alpha(D')=a$ and $\lambda(D')=a-1$. Hence $g(a)\ge a$.
\end{proof}

\section*{AI Declaration}
ChatGPT was utilized to assist the authors in exploring proof strategies and
refining the presentation of this manuscript. All mathematical arguments and
proofs in the final manuscript were constructed and verified by the authors,
who take full responsibility for all results.

\begingroup
\setstretch{1.02}

\endgroup
\end{document}